\documentclass[11pt]{article}

\usepackage[T1]{fontenc}
\usepackage{lmodern}
\usepackage[margin=1in]{geometry}
\usepackage{microtype}

\usepackage{amsmath,amssymb,amsthm,mathtools}
\usepackage{bm}

\usepackage{graphicx}
\graphicspath{{figures/}}
\usepackage{booktabs}
\usepackage{array}

\usepackage[shortlabels]{enumitem}
\usepackage[numbers,sort&compress]{natbib}
\usepackage{xcolor}
\usepackage[colorlinks=true,linkcolor=blue,citecolor=blue,urlcolor=blue]{hyperref}
\usepackage[capitalise,noabbrev]{cleveref}

\theoremstyle{plain}
\newtheorem{theorem}{Theorem}[section]

\newtheorem{proposition}[theorem]{Proposition}
\newtheorem{corollary}[theorem]{Corollary}
\newtheorem{question}[theorem]{Question}

\theoremstyle{definition}

\theoremstyle{remark}
\newtheorem{remark}[theorem]{Remark}

\newcommand{\R}{\mathbb{R}}

\newcommand{\abs}[1]{\left\lvert #1\right\rvert}
\newcommand{\opnorm}[1]{\left\lVert #1\right\rVert_{\mathrm{op}}}

\title{A Rank-One Counterexample to a\\
Four-Matrix Operator-Norm Conjecture}
\author{Jinze Zhao\\University of California, San Diego\\\texttt{jiz419@ucsd.edu}}
\date{}

\begin{document}

\maketitle

\begin{abstract}
Zhang conjectured in 2018 that, for positive semidefinite matrices
$A,B,C,D$,
\[
 \opnorm{A(BC+CB)D+D(BC+CB)A}
 \leq \frac{1}{64}\opnorm{A+B+C+D}^{4}.
\]
The inequality was proposed as a sufficient four-matrix estimate toward the
$m=n=4$ case of the Recht--R\'{e} noncommutative arithmetic--geometric mean
problem, motivated by sampling without replacement in randomized
optimization.  We disprove Zhang's conjecture with four rank-one
$2\times2$ positive semidefinite matrices whose sum is the identity.  For
this quadruple the two sides, after removal of the conjectured coefficient,
differ by the exact factor $1+\sqrt 2$.  We embed the example in a natural
four-parameter rank-one family and prove that this violation factor is best
possible within that family.  Finally, we give an explicit positive definite
perturbation, showing that singularity of the rank-one matrices is not the
source of failure.  The counterexample concerns Zhang's stronger sufficient
estimate only; it does not disprove the still-open general $m=4$ case of the
Recht--R\'{e} inequality.

\end{abstract}

% \tableofcontents
% \newpage

\section{Introduction}
\label{sec:introduction}

Randomized optimization algorithms repeatedly choose samples from a finite
pool.  A basic design choice is whether to sample with replacement or to
randomly reshuffle the pool and sample without replacement.  In work presented
at COLT 2012, \citet{recht2012toward} connected a comparison of these schemes
for least-squares optimization and the randomized Kaczmarz algorithm to a
noncommutative arithmetic--geometric mean inequality.  Their conjecture asks,
roughly, whether the operator norm of the average of matrix products with
distinct indices is bounded by the corresponding average that permits
repetitions.

The conjecture stimulated a sequence of matrix inequalities.  The cases of
products of two and three matrices admit positive results; see
\citet{recht2012toward}, \citet{israel2016arithmetic}, and
\citet{zhang2018note}.  \citet{lai2020false} later showed that the full
Recht--R\'{e} conjecture fails at product length five, using a
noncommutative Positivstellensatz and semidefinite programming.  Their
computation verified the original inequality at $(m,n)=(4,4)$ and $(4,5)$,
and the general $m=4$ case remains open.

In the concluding section of his short note, \citet{zhang2018note}
proposed the following elementary-looking estimate as a route to the
$(m,n)=(4,4)$ case.  Throughout, $\opnorm{\cdot}$ denotes the operator norm.

\begin{question}[Zhang's four-matrix conjecture]
\label{conj:zhang}
For every four positive semidefinite matrices $A,B,C,D$ of the same size, is
\begin{equation}
 \opnorm{A(BC+CB)D+D(BC+CB)A}
 \leq \frac{1}{64}\opnorm{A+B+C+D}^{4}?
 \label{eq:zhang}
\end{equation}
\end{question}

Zhang reported that simulations supported \cref{eq:zhang}.  The estimate is
homogeneous of degree four, and its coefficient is precisely what is needed
when six four-word blocks are combined by the triangle inequality.  It is,
however, strictly stronger than the fully symmetrized Recht--R\'{e}
inequality.

This note gives a negative answer to \cref{conj:zhang}.  The obstruction is
already two-dimensional and uses four rank-one matrices.  After normalizing
their sum to the identity, the left-hand side of \cref{eq:zhang} equals
$(1+\sqrt 2)/64$, not at most $1/64$.  Thus the failure is by the exact
multiplicative factor $1+\sqrt2$.

The example is not an isolated numerical accident.  We place it in a
four-parameter family generated by the coordinate axes and the two diagonals
of $\R^2$.  A trace bound followed by the scalar AM--GM inequality proves
that our normalized weights maximize the ratio in \cref{eq:zhang} over this
family.  We also perturb all four matrices by $10^{-2}I$ and verify
the strict reverse inequality exactly, producing a positive definite
counterexample.

The distinction between the auxiliary conjecture and its parent problem is
important.  For the rank-one quadruple below, the sum of all $24$ distinct
four-letter products satisfies the original $(4,4)$ Recht--R\'{e}
inequality.  Our result therefore eliminates one proposed proof route; it
does not settle the $m=4$ parent problem.

\paragraph{Literature status.}
The conjecture appeared in the 2018 journal version of Zhang's note.  A
targeted search through August 11, 2026 for the exact expression, statement,
paper title, and citing literature found no prior counterexample.  Because no
finite search can certify priority, the present document should be treated as
a research draft pending expert review and a complete citation search.

\section{The rank-one counterexample}
\label{sec:counterexample}

We first give the counterexample in a normalization for which the right-hand
side of \cref{eq:zhang} is simply $1/64$.

\begin{theorem}
\label{thm:counterexample}
Zhang's four-matrix conjecture is false, already for real symmetric
$2\times2$ matrices.  In fact, let
\begin{equation}
\begin{aligned}
A&=\frac12\begin{pmatrix}1&0\\0&0\end{pmatrix},
&B&=\frac12\begin{pmatrix}0&0\\0&1\end{pmatrix},\\[3pt]
C&=\frac14\begin{pmatrix}1&-1\\-1&1\end{pmatrix},
&D&=\frac14\begin{pmatrix}1&1\\1&1\end{pmatrix}.
\end{aligned}
\label{eq:four-matrices}
\end{equation}
Then $A,B,C,D\succeq0$, their sum is $I_2$, and
\begin{equation}
 \opnorm{A(BC+CB)D+D(BC+CB)A}
 =\frac{1+\sqrt2}{64}>\frac1{64}.
 \label{eq:exact-violation}
\end{equation}
Consequently, the ratio of the left-hand side of \cref{eq:zhang} to its
conjectured upper bound is exactly $1+\sqrt2$.
\end{theorem}

\begin{proof}
Each matrix in \cref{eq:four-matrices} is a nonnegative multiple of a rank-one
outer product:
\[
 A=\frac12 e_1e_1^{\mathsf T},\quad
 B=\frac12 e_2e_2^{\mathsf T},\quad
 C=\frac14(e_1-e_2)(e_1-e_2)^{\mathsf T},\quad
 D=\frac14(e_1+e_2)(e_1+e_2)^{\mathsf T}.
\]
Thus all four matrices are positive semidefinite.  Moreover,
\[
 A+B=\frac12 I_2,\qquad C+D=\frac12 I_2,
\]
so $A+B+C+D=I_2$.  Direct multiplication gives
\[
 BC+CB=\frac18\begin{pmatrix}0&-1\\-1&2\end{pmatrix}
\]
and hence
\begin{equation}
 M:=A(BC+CB)D+D(BC+CB)A
 =\frac1{64}\begin{pmatrix}-2&-1\\-1&0\end{pmatrix}.
 \label{eq:M-counterexample}
\end{equation}
The two eigenvalues of the symmetric matrix in \cref{eq:M-counterexample}
are $(-1+\sqrt2)/64$ and $(-1-\sqrt2)/64$.  Its operator norm is therefore
$(1+\sqrt2)/64$.  By contrast, the right-hand side of \cref{eq:zhang} is
$\opnorm{I_2}^4/64=1/64$, which proves \cref{eq:exact-violation}.
\end{proof}

The normalization in \cref{eq:four-matrices} also yields an immediate lower
bound on any corrected universal coefficient.

\begin{corollary}
\label{cor:coefficient}
If a constant $K$ satisfies
\[
 \opnorm{A(BC+CB)D+D(BC+CB)A}
 \leq K\opnorm{A+B+C+D}^{4}
\]
for every positive semidefinite quadruple, then
$K\geq(1+\sqrt2)/64$.
\end{corollary}

\section{Optimality inside a natural four-ray family}
\label{sec:family}

The four matrices in \cref{eq:four-matrices} lie on the rays generated by the
two coordinate axes and the two diagonals of $\R^2$.  The following result
shows that their weights are not accidental: they maximize the violation
ratio over this family.

\begin{proposition}
\label{prop:family-optimality}
Let
\[
 P=e_1e_1^{\mathsf T},\quad Q=e_2e_2^{\mathsf T},\quad
 R=(e_1-e_2)(e_1-e_2)^{\mathsf T},\quad
 S=(e_1+e_2)(e_1+e_2)^{\mathsf T}.
\]
For nonnegative scalars $a,b,c,d$, not all zero, set
$A=aP$, $B=bQ$, $C=cR$, and $D=dS$.  Then
\begin{equation}
 \frac{\opnorm{A(BC+CB)D+D(BC+CB)A}}
      {\opnorm{A+B+C+D}^{4}}
 \leq \frac{1+\sqrt2}{64}.
 \label{eq:family-bound}
\end{equation}
Equality holds if and only if
$(a,b,c,d)=\lambda(2,2,1,1)$ for some $\lambda>0$.  In particular, the matrices in
\cref{eq:four-matrices} attain equality in \cref{eq:family-bound}.
\end{proposition}

\begin{proof}
If one of the weights is zero, then the numerator vanishes and the assertion
is immediate.  We may therefore assume that all four weights are positive.
The expression in the numerator is multilinear in the four matrices.  The
unweighted generators satisfy
\[
 P(QR+RQ)S+S(QR+RQ)P
 =\begin{pmatrix}-2&-1\\-1&0\end{pmatrix},
\]
whose operator norm is $1+\sqrt2$.  Consequently, the numerator of
\cref{eq:family-bound} equals $(1+\sqrt2)abcd$.

Write $H=A+B+C+D$.  Since $H\succeq0$ is $2\times2$,
\[
 \opnorm{H}\geq\frac{\operatorname{tr}H}{2}
 =\frac{a+b+2c+2d}{2}.
\]
The scalar arithmetic--geometric mean inequality applied to
$a,b,2c,2d$ gives
\[
 \opnorm{H}^{4}
 \geq \left(\frac{a+b+2c+2d}{2}\right)^4
 \geq 64abcd.
\]
Substitution proves \cref{eq:family-bound}.

Equality in the scalar AM--GM step requires $a=b=2c=2d>0$.  Under these
relations $H$ is a scalar multiple of $I_2$, so equality also holds in the
trace bound.  Conversely, equality in \cref{eq:family-bound} forces equality
in both displayed inequalities and hence
$(a,b,c,d)=\lambda(2,2,1,1)$ with $\lambda>0$.
\end{proof}

\begin{remark}
Proposition~\ref{prop:family-optimality} is a family-wise statement.  It does
not assert that $(1+\sqrt2)/64$ is the best universal coefficient over all
positive semidefinite matrices in arbitrary dimensions.
\end{remark}

\section{A strictly positive definite counterexample}
\label{sec:pd}

Although the construction above is most transparent in rank-one form, its
failure does not depend on singularity.  Adding the same small multiple of
the identity to all four matrices produces a fully interior counterexample.

\begin{theorem}
\label{thm:pd-counterexample}
Let $A,B,C,D$ be the matrices in \cref{eq:four-matrices}, and for
$\delta>0$ set
\[
 A_\delta=A+\delta I_2,\quad B_\delta=B+\delta I_2,\quad
 C_\delta=C+\delta I_2,\quad D_\delta=D+\delta I_2.
\]
For $\delta=1/100$, all four matrices are positive definite and violate
\cref{eq:zhang} strictly.
\end{theorem}

\begin{proof}
Every matrix in \cref{eq:four-matrices} has eigenvalues $0$ and $1/2$.
Thus each perturbed matrix has eigenvalues $\delta$ and $1/2+\delta$, and is
positive definite.  Also
\begin{equation}
 A_\delta+B_\delta+C_\delta+D_\delta=(1+4\delta)I_2.
 \label{eq:pd-sum}
\end{equation}
Put $t=\delta^2(1+2\delta)^2$.  A direct expansion yields
\begin{align}
 M_\delta
 &:=A_\delta(B_\delta C_\delta+C_\delta B_\delta)D_\delta
   +D_\delta(B_\delta C_\delta+C_\delta B_\delta)A_\delta \notag\\
 &=\begin{pmatrix}
 t-\frac1{32}-\frac{\delta}{16}&-\frac1{64}-\frac{\delta}{16}\\[2pt]
 -\frac1{64}-\frac{\delta}{16}&t+\frac{\delta}{16}
 \end{pmatrix} \notag\\
 &=\left(t-\frac1{64}\right)I_2
   +\left(\frac1{64}+\frac{\delta}{16}\right)
     \begin{pmatrix}-1&-1\\-1&1\end{pmatrix}.
 \label{eq:pd-block}
\end{align}
At $\delta=1/100$, \cref{eq:pd-block} becomes
\[
 M_{1/100}=\frac1{12500000}
 \begin{pmatrix}-397137&-203125\\-203125&9113\end{pmatrix}.
\]
Because this matrix is symmetric, its operator norm is at least the absolute
value of the Rayleigh quotient at $e_1$:
\[
 \opnorm{M_{1/100}}\geq\abs{e_1^{\mathsf T}M_{1/100}e_1}
 =\frac{397137}{12500000}.
\]
On the other hand, \cref{eq:pd-sum} gives
\[
 \frac1{64}\opnorm{A_{1/100}+B_{1/100}+C_{1/100}+D_{1/100}}^4
 =\frac1{64}\left(\frac{26}{25}\right)^4
 =\frac{228488}{12500000}.
\]
The former exceeds the latter by at least
$168649/12500000>0$, proving the strict violation.
\end{proof}

\begin{remark}[Continuity]
The existence of positive definite counterexamples also follows immediately
from the strict gap in \cref{eq:exact-violation} and continuity.  The explicit
calculation above supplies a rational perturbation and a fully exact
certificate.
\end{remark}

\section{Relation to the Recht--R\'{e} conjecture}
\label{sec:parent}

We close the argument by recording exactly what the counterexample does and
does not imply.  Let $X_1=A,X_2=B,X_3=C,X_4=D$, and define the sum of the
$24$ distinct four-letter words by
\[
 \mathcal S(A,B,C,D)
 :=\sum_{\sigma\in S_4}
 X_{\sigma(1)}X_{\sigma(2)}X_{\sigma(3)}X_{\sigma(4)}.
\]
The $(m,n)=(4,4)$ instance of the original Recht--R\'{e} inequality is
\begin{equation}
 \frac1{24}\opnorm{\mathcal S(A,B,C,D)}
 \leq \frac1{4^4}\opnorm{(A+B+C+D)^4}.
 \label{eq:rr44}
\end{equation}
For positive semidefinite $H=A+B+C+D$, this is equivalent to
\begin{equation}
 \opnorm{\mathcal S(A,B,C,D)}\leq\frac3{32}\opnorm{H}^{4}.
 \label{eq:rr44-equivalent}
\end{equation}

The $24$ words partition into six blocks, indexed by the unordered pair of
outer letters.  Indeed, every word has a unique unordered endpoint pair.
If $\{X,Y,U,V\}=\{A,B,C,D\}$, the four words with outer pair $\{X,Y\}$ sum
to
\[
 XUVY+XVUY+YUVX+YVUX
 =X(UV+VU)Y+Y(UV+VU)X.
\]
Applying Zhang's proposed $1/64$ estimate to each block and then the triangle
inequality would give $6/64=3/32$, exactly \cref{eq:rr44-equivalent}.  This
explains why \cref{eq:zhang} would have been sufficient, but not necessary,
for the parent inequality.

For the matrices in \cref{eq:four-matrices}, an exact summation of the six
blocks gives
\begin{equation}
 \mathcal S(A,B,C,D)=-\frac1{16}I_2;
 \label{eq:distinct-sum}
\end{equation}
see \cref{app:block-table}.  Therefore
\[
 \frac1{24}\opnorm{\mathcal S(A,B,C,D)}=\frac1{384}
 <\frac1{256}
 =\frac1{4^4}\opnorm{(A+B+C+D)^4}.
\]
The same quadruple that disproves Zhang's block estimate thus satisfies the
original Recht--R\'{e} inequality strictly.  In this example the six blocks
exhibit substantial cancellation, which the blockwise triangle-inequality
argument necessarily discards.

\section{Conclusion}
\label{sec:conclusion}

Zhang's proposed four-matrix operator-norm inequality fails for a normalized
quadruple of rank-one $2\times2$ positive semidefinite matrices.  The
counterexample is exact, elementary, and violates the conjectured bound by the
factor $1+\sqrt2$.  Within the natural four-ray family generated by the two
coordinate axes and two diagonals, this factor is optimal.  An explicit
positive definite perturbation shows that the obstruction persists in the
interior of the positive semidefinite cone.

The result removes a sufficient blockwise route to the $(4,4)$
Recht--R\'{e} inequality, but it does not refute that parent statement.  In
fact, the counterexample satisfies the fully symmetrized inequality strictly.
Two questions remain natural: whether the coefficient
$(1+\sqrt2)/64$ is valid beyond the four-ray family, and what alternative
four-matrix estimates might still establish or clarify the general $m=4$
case of the noncommutative arithmetic--geometric mean problem.

\section{Disclosure}
\label{sec:disclosure}
The proof strategy and counterexample were produced by OpenAI’s GPT-5.6 Sol Ultra through Codex in
response to prompts from the author. Codex was also used to revise
the exposition and prepare the LaTeX manuscript. The author selected the
problem, directed the interactions and revisions, and is the sole named author. The AI system is acknowledged as a reasoning and writing tool, not
as an author. This disclosure is not a substitute for independent expert
mathematical review.
\bibliographystyle{plainnat}
\bibliography{references}

\appendix
\section{The six-block calculation}
\label{app:block-table}

For completeness, \cref{tab:six-blocks} lists all six blocks for the matrices
in \cref{eq:four-matrices}.  Each displayed matrix has been multiplied by
$64$.  The middle letters in a row are the two elements of
$\{A,B,C,D\}\setminus\{X,Y\}$, and the corresponding block is
$X(UV+VU)Y+Y(UV+VU)X$.

\begin{table}[htbp]
\centering
\caption{Exact decomposition of the $24$ distinct words into six blocks.}
\label{tab:six-blocks}
\renewcommand{\arraystretch}{1.35}
\begin{tabular}{c@{\qquad}c}
\toprule
Outer pair $\{X,Y\}$ & $64\,[X(UV+VU)Y+Y(UV+VU)X]$ \\
\midrule
$\{A,B\}$ & $\begin{pmatrix}0&0\\0&0\end{pmatrix}$ \\
$\{A,C\}$ & $\begin{pmatrix}-2&1\\1&0\end{pmatrix}$ \\
$\{A,D\}$ & $\begin{pmatrix}-2&-1\\-1&0\end{pmatrix}$ \\
$\{B,C\}$ & $\begin{pmatrix}0&1\\1&-2\end{pmatrix}$ \\
$\{B,D\}$ & $\begin{pmatrix}0&-1\\-1&-2\end{pmatrix}$ \\
$\{C,D\}$ & $\begin{pmatrix}0&0\\0&0\end{pmatrix}$ \\
\bottomrule
\end{tabular}
\end{table}

Summing the right column gives $-4I_2$.  After restoring the common factor
$1/64$, this proves \cref{eq:distinct-sum}.

\section{Exact arithmetic for the positive definite example}
\label{app:pd-arithmetic}

At $\delta=1/100$, the quantities in \cref{eq:pd-block} are
\[
 t=\frac{2601}{25000000},\qquad
 \frac1{64}+\frac{\delta}{16}=\frac{13}{800}.
\]
The eigenvalues of \cref{eq:pd-block} are
\[
 t-\frac1{64}\ \pm\ \sqrt2
       \left(\frac1{64}+\frac{\delta}{16}\right).
\]
Because $t<1/64$, the eigenvalue with the minus sign has the larger absolute
value.  Consequently,
\[
 \opnorm{M_{1/100}}
 =\frac{388024}{25000000}+\frac{13\sqrt2}{800},
 \qquad
 \frac1{64}\opnorm{A_{1/100}+B_{1/100}+C_{1/100}+D_{1/100}}^4
 =\frac{456976}{25000000}.
\]
Their difference equals
\[
 \frac{406250\sqrt2-68952}{25000000}>0,
\]
which also gives the exact norm certificate behind
\cref{thm:pd-counterexample}.

\end{document}